\documentclass[11pt,a4paper,reqno]{amsart}

\usepackage[T1]{fontenc}
\usepackage{lmodern}
\usepackage[margin=2.55cm]{geometry}
\usepackage{amsmath,amssymb,amsthm,mathtools}
\usepackage{amscd}
\usepackage{bm}
\usepackage{booktabs,array}
\usepackage{enumitem}
\usepackage{xcolor}
\usepackage{microtype}
\usepackage[colorlinks=true,linkcolor=blue!55!black,
            citecolor=green!40!black,urlcolor=blue!65!black]{hyperref}
\usepackage[nameinlink,noabbrev]{cleveref}

\allowdisplaybreaks
\setlist{nosep,leftmargin=2em}
\newtheorem{theorem}{Theorem}[section]
\newtheorem{proposition}[theorem]{Proposition}
\newtheorem{lemma}[theorem]{Lemma}
\newtheorem{corollary}[theorem]{Corollary}

\newtheorem{conjecture}[theorem]{Conjecture}
\theoremstyle{definition}
\newtheorem{definition}[theorem]{Definition}
\newtheorem{remark}[theorem]{Remark}

\newcommand{\kk}{\Bbbk}
\newcommand{\hdet}{\operatorname{hdet}}
\newcommand{\gldim}{\operatorname{gldim}}

\newcommand{\GKdim}{\operatorname{GKdim}}
\newcommand{\Kdim}{\operatorname{Kdim}}
\newcommand{\End}{\operatorname{End}}
\newcommand{\Hom}{\operatorname{Hom}}
\newcommand{\Ext}{\operatorname{Ext}}
\newcommand{\gEnd}{\mathop{\underline{\mathrm{End}}}\nolimits}
\newcommand{\gHom}{\mathop{\underline{\mathrm{Hom}}}\nolimits}
\newcommand{\gExt}{\mathop{\underline{\mathrm{Ext}}}\nolimits}

\newcommand{\Ann}{\operatorname{Ann}}
\newcommand{\Spec}{\operatorname{Spec}}
\newcommand{\Supp}{\operatorname{Supp}}
\newcommand{\Irr}{\operatorname{Irr}}
\newcommand{\pd}{\operatorname{pd}}
\newcommand{\id}{\operatorname{id}}
\newcommand{\coker}{\operatorname{Coker}}
\newcommand{\tr}{\operatorname{tr}}
\newcommand{\Tr}{\operatorname{Tr}}
\newcommand{\ord}{\operatorname{ord}}
\newcommand{\htp}{\operatorname{ht}}
\newcommand{\op}{\mathrm{op}}
\newcommand{\hsmash}{\mathbin{\#}}
\newcommand{\mcI}{\mathcal I}

\title[Pertinency, Primeness, and Auslander Isomorphisms]
{Pertinency, Prime Smash Products, and Auslander Isomorphisms
for Graded Algebras}
\author{Haonan Li}
\author{Ruipeng Zhu}
\address{School of Mathematics\\
Shanghai University of Finance and Ecnomics\\
 Shanghai, 200433\\
China}

\email{lihaonan@mail.shufe.edu.cn, zhuruipeng@sufe.edu.cn}
\thanks{Haonan Li is supported by the Fundamental Research Funds for the Central Universities and the National Natural Science Foundation of China (Grant No.\@ 1260011206).
Ruipeng Zhu is supported by the National Natural Science Foundation of China (Grant No.\@ 12301052).}

\begin{document}



\begin{abstract}
We study pertinency, reflection numbers, primeness of smash products and Auslander morphisms for finite group actions and semisimple Hopf actions on noetherian connected graded algebras over a field of characteristic zero.
For a finite group $G$ acting faithfully by graded automorphisms on such an algebra $R$ of finite global dimension and finite GK-dimension, we prove that
the reflection number is no more than the pertinency without any further homological assumptions.
This settles a conjecture of Bao, He, and Zhang without requiring Koszulity, AS-regularity, or the Cohen--Macaulay property.

For a finite-dimensional semisimple Hopf algebra $H$ acting homogeneously and inner faithfully on a noetherian connected graded PI AS-regular algebra $R$, we prove that $R\hsmash H$ is prime, with no assumption on the homological determinant.
If the homological determinant is trivial, we further prove the Auslander morphism
$R\hsmash H\cong\gEnd_{R^H}(R)$ is an isomorphism
in this PI setting and in the setting for faithful finite group actions on noetherian connected graded Koszul GK-Cohen--Macaulay AS-regular algebras of GK-dimension at least two.
These give affirmative answers to the conjecture of Chan, Kirkman, Walton, and Zhang in the two settings.
\end{abstract}

\maketitle
\tableofcontents

\section{Introduction}
Throughout, $\kk$ is a field of characteristic zero (not necessarily algebraically closed).
This paper studies related dimensions for finite group actions and the ring structure of smash products arising from semisimple Hopf actions, together with noncommutative Auslander isomorphisms under additional hypotheses.

Let $V$ be a finite-dimensional $\kk$-vector space, let $S=\kk[V]$, and let a finite group $G\subseteq \operatorname{GL}(V)$ act linearly on $S$.  
Then there is a natural morphism from the skew group algebra $S\hsmash\kk G$ to the endomorphism ring $\End_{S^G}(S)$ of $S$ over the invariant ring $S^G$:
\begin{equation}
  \Phi_{S,G}:S\hsmash\kk G\longrightarrow \End_{S^G}(S),
  \qquad
  \Phi_{S,G}(s\hsmash g)(x)=s\,g(x).
  \label{eq:intro-classical-map}
\end{equation}
A pseudo-reflection is a non-identity element of $\operatorname{GL}(V)$ that fixes a hyperplane in $V$, and $G$ is called \emph{small} when it contains no pseudo-reflections.
The classical Auslander theorem asserts that \eqref{eq:intro-classical-map} is an isomorphism when $G$ is small; see \cite{Auslander-purity,Auslander-rational}.  

The condition, $G$ being small, is complementary to the
Chevalley--Shephard--Todd theorem \cite{Chevalley,Shephard-Todd}, which states that
the invariant ring under the action of a finite linear group is a polynomial ring precisely when this group is generated by pseudo-reflections.  
Thus reflections lead to regular invariant rings, but in this case, \eqref{eq:intro-classical-map} is not an isomorphism,
whereas small groups lead to singular invariant rings and \eqref{eq:intro-classical-map} being an isomorphism.  
These two phenomena are basic ingredients in the study of quotient singularities and in the McKay correspondence; see, for example, \cite{Iyama-Takahashi}.

The condition on determinant gives a second classical thread.  
Since a nontrivial pseudo-reflection has nontrivial determinant,
$G\subseteq \operatorname{SL}(V)$ implies that $G$ is small.
Watanabe's theorem \cite{Watanabe-I,Watanabe-II} relates the same determinant condition to the Gorenstein property of $S^G$.  
Consequently, for a finite subgroup of $\operatorname{SL}(V)$, the Gorenstein and Auslander aspects 
occur simultaneously, although the exact hypothesis in the
Auslander theorem is that $G$ is small rather than its elements have determinant one.  
This classical picture provides the model for the  noncommutative setting.

Artin--Schelter (for short, AS) regular algebras, introduced in \cite{AS}, provide a class of noncommutative analogues of polynomial rings.
The Hopf actions on AS-regular algebras are the generalization of the group actions on polynomial rings.
And the ordinary determinant is replaced by the homological determinant $\hdet:H\to\kk$ (see \cite{Jorgensen-Zhang,KKZ-Gorenstein} or \Cref{def:homological-det}). 
For a finite-dimensional semisimple Hopf algebra $H$ acting homogeneously on an AS-regular algebra $R$, 
let $R^H$ be the invariant ring, $R\hsmash H$ be the smash product, and then the natural Auslander map becomes
\begin{equation}
  \Phi_{R,H}:R\hsmash H\longrightarrow \gEnd_{R^H}(R),
  \qquad
  \Phi_{R,H}(r \hsmash h)(x) = r \,(h \rightharpoonup x).
  \label{eq:intro-hopf-map}
\end{equation}
The ring structure of $R\hsmash H$ is a related question.
For a noetherian domain $R$ and a finite-dimensional semisimple Hopf algebra $H$, primeness of $R\hsmash H$ is equivalent to injectivity of the Auslander map; see \cite[Lemma~1.16]{Zhu} and \cite{BCF,Skryabin-invariants}.
In the PI AS-regular setting, we study the primeness of $R\hsmash H$
and then use it to study the Auslander isomorphism under that additional condition.

The part of invariant theory under Hopf actions was developed in \cite{Jorgensen-Zhang,KKZ-Gorenstein}. 
Under the standard noetherian connected graded hypotheses, trivial homological determinant implies that $R^H$ is AS-Gorenstein.  

The part of endomorphism rings is subtler.  
Chan, Kirkman, Walton, and Zhang proposed the semisimple Hopf version of the noncommutative Auslander conjecture in their work on the noncommutative McKay correspondence \cite{CKWZ-I,CKWZ-II}: 
if $R$ is AS-regular and the homogeneous inner faithful $H$-action on $R$ has trivial homological determinant, then \eqref{eq:intro-hopf-map} should be an isomorphism.  
They proved the conjecture in global dimension two and developed the associated McKay theory.

Bao, He, and Zhang studied this conjecture using pertinency in \cite{BHZ-Auslander,BHZ-pertinency}.
If $t\in H$ is the normalized integral, set $B=R\hsmash H$, $e=1\hsmash t$, and $\bar{B}=B/BeB$.
The pertinency of the action is defined to be $p(R,H)=\GKdim R-\GKdim \bar{B}$, where $\GKdim$ denotes the Gelfand--Kirillov dimension.
For a noetherian connected graded AS-regular algebra that is GK-Cohen--Macaulay (see \Cref{def:GK-Cohen-Macaulay}), they showed that \eqref{eq:intro-hopf-map} is an isomorphism if and only if $p(R,H)\geq2$ \cite[Theorem 0.3]{BHZ-pertinency} (or see \Cref{thm:BHZ-criterion}).
They also identified this condition with homological smallness.  
Conjecture~0.4 in \cite{BHZ-pertinency} predicts that trivial homological determinant forces $p(R,H)\geq2$.

For a finite group $G$ acting on graded algebra by graded automorphisms, 
the trace of a quasi-reflection was introduced by Kirkman--Kuzmanovich--Zhang \cite{KKZ-rigidity}.
Bao--He--Zhang \cite{BHZ-pertinency} later defined the reflection number of $g$ to be
\[
  r_R(g)=\GKdim R-\ord_{t=1}\Tr_R(g,t),
\]
for $1\ne g\in G$, 
where $\Tr_R(g,t)$ is the graded trace and $\ord_{t=1}$ denotes pole order.
The element $g$ is called a quasi-reflection when $r_R(g)=1$, 
and the reflection number of the action is
\[
  r(R,G)=\min_{1\ne g\in G}r_R(g);
\]
see \Cref{def:graded-trace,def:reflection-number}.  
This terminology recovers the classical one.
Indeed, for $S=\kk[V]$ and a finite-order $g\in\operatorname{GL}(V)$,
$g$ is a quasi-reflection of $S$ if and only if it is a pseudo-reflection of $V$.  
Thus conventional smallness below extends the classical smallness condition.
Bao--He--Zhang Conjecture~0.9 in \cite{BHZ-pertinency} states when $R$ is Koszul, GK-Cohen--Macaulay and AS-regular,
\begin{equation}
  p(R,G)\geq r(R,G).
  \label{eq:intro-pr-conjecture}
\end{equation}
When $r(R,G)\geq2$, the group is
called conventionally small; 
when $R$ is Cohen--Macaulay,
\eqref{eq:intro-pr-conjecture} would then imply the Auslander isomorphism.

Before stating the results of this paper, we briefly review the main developments leading to them.  
The noncommutative Auslander theorem has been studied for several classes of algebras and actions.
Mori and Ueyama introduced ample group actions on AS-regular algebras and studied their relations to noncommutative isolated singularities and the noncommutative Auslander theorem \cite{Mori,Mori-Ueyama}.
Bao, He, and Zhang proved noncommutative Auslander theorems for certain PI local and connected graded algebras. 
They also studied enveloping algebras, congenial algebras, skew polynomial algebras, and graded down--up algebras \cite{BHZ-Auslander}.
In \cite{BHZ-pertinency}, they introduced pertinency and used it to study the Auslander isomrphism. 
They also obtained bounds on pertinency for cyclic permutation actions on $(-1)$-skew polynomial rings.
Gaddis, Kirkman, Moore, and Won proved the noncommutative Auslander theorem for several families of permutation actions on noncommutative algebras \cite{GKMW}.
The invariant ring and reflection theory
underlying these developments was built in
\cite{Kirkman-Kuzmanovich,KKZ-rigidity,KKZ-Gorenstein}.
He, Van Oystaeyen, and Zhang used dense Galois extensions to give another criterion for the Auslander isomorphism when the pertinency is maximal \cite{HVZ}.

For PI AS-regular algebras, that is, AS-regular algebras satisfying polynomial identities, 
the second author proved the noncommutative Auslander theorem holds for group actions and coactions with trivial homological determinant \cite{Zhu}.  
His proof uses a criterion given by Buchweitz \cite{Buchweitz} and the structure of PI AS-regular rings.
The results \Cref{thm:intro-B} below extend this to arbitrary finite-dimensional semisimple Hopf actions.

Against this background, we now state the main results of the paper.  
The first result proves \eqref{eq:intro-pr-conjecture} and weakens the homological assumptions appearing in its original formulation.

\begin{theorem}
\label[theorem]{thm:intro-A}
Let $R$ be a noetherian connected graded $\kk$-algebra with finite global dimension and finite GK-dimension.  
Let $G$ be a nontrivial finite group acting faithfully on $R$ by graded automorphisms.  
Then
\[
  p(R,G)\geq r(R,G).
\]
\end{theorem}

Note that neither Koszulity nor the AS-Gorenstein or Cohen--Macaulay property is used in this argument.

Under the Koszul hypotheses,  
trivial homological determinant implies the group is conventionally small, i.e., $r(R,G)\geq2$.
Combining \Cref{thm:intro-A} with the Bao--He--Zhang criterion (\Cref{thm:BHZ-criterion}),
it follows that the noncommutative Auslander theorem holds for conventionally small finite group actions on Koszul GK-Cohen--Macaulay AS-regular algebras.
This proves the Chan--Kirkman--Walton--Zhang conjecture for finite group actions in the Koszul GK-Cohen--Macaulay case.

\begin{theorem}
\label[theorem]{thm:intro-group-Auslander}
Let $R$ be a noetherian connected graded Koszul GK-Cohen--Macaulay AS-regular $\kk$-algebra of GK-dimension at least two.
Let $G$ be a nontrivial finite group acting faithfully on $R$ by graded automorphisms.  
If the action has trivial homological determinant, then the natural map
\[
  \Phi_{R, G}: R\hsmash\kk G\longrightarrow \gEnd_{R^G}(R)
\]
is an isomorphism of graded algebras.
\end{theorem}

If $R=\kk[V]$, then quasi-reflections are precisely pseudo-reflections and the
homological determinant is same as the ordinary determinant.
A non-identity pseudo-reflection has determinant different from one, 
so $G\subseteq\operatorname{SL}(V)$ implies that $G$ is small.  
We propose the corresponding statement for general graded AS-regular algebras.

\begin{conjecture}
\label[conjecture]{conj:intro-nonKoszul-smallness}
Let $R$ be a noetherian connected graded GK-Cohen--Macaulay AS-regular $\kk$-algebra of GK-dimension at least two.  
Let $G$ be a nontrivial finite group acting faithfully on $R$ by graded automorphisms.  
If the action has trivial homological determinant, then it is conventionally small, that is,
\[
  r(R,G)\geq2.
\]
\end{conjecture}

If this conjecture holds, then \Cref{thm:intro-A}, 
together with the Bao--He--Zhang criterion (\Cref{thm:BHZ-criterion}), removes the Koszul hypothesis from \Cref{thm:intro-group-Auslander}.

Our third main result treats arbitrary semisimple Hopf actions in the PI case.

\begin{theorem}
\label[theorem]{thm:intro-B}
Let $R$ be a noetherian connected graded PI AS-regular $\kk$-algebra.
Let $H$ be a finite-dimensional semisimple Hopf algebra acting on $R$ homogeneously and inner faithfully.  
\begin{enumerate}[label=\textup{(\arabic*)}]
\item \label{item:intro-B-prime}
  The smash product $R\hsmash H$ is prime.
\item \label{item:intro-B-Auslander}
  If $\hdet=\varepsilon$, then the natural map
  \[
    \Phi_{R, H}: R\hsmash H\longrightarrow \gEnd_{R^H}(R)
  \]
  is an isomorphism of graded algebras.
\end{enumerate}
\end{theorem}

\Cref{thm:intro-B}\ref{item:intro-B-prime} study the ring structure of smash products, 
and it is independent of the assumption on homological determinant in \Cref{thm:intro-B}\ref{item:intro-B-Auslander}.

The remainder of the paper is organized as follows.
Section~2 fixes the common notations. 
Section~3 uses graded traces to prove the pertinency bound in \Cref{thm:intro-A} and the Auslander isomorphism for group actions is proved in \Cref{thm:intro-group-Auslander}.
Section~4 proves the primeness of smash product in \Cref{thm:intro-B}, then proves the Auslander isomorphism in PI case.

\section{Preliminaries}

All algebras are $\kk$-algebras and all tensor products without a displayed subscript are over $\kk$.  
We follow the conventions of
Bao--He--Zhang \cite{BHZ-Auslander,BHZ-pertinency} for grade, pertinency, and
homological smallness, 
and the conventions of Kirkman--Kuzmanovich--Zhang \cite{KKZ-Gorenstein} for the homological determinant.

\subsection{Graded algebras}
A $\mathbb{Z}$-graded $\kk$-space $M$ is called \emph{locally finite} if every $M_i$ is finite-dimensional; is called \emph{bounded-below} (resp. \emph{bounded-above}) if $M_i=0$ for $i\ll 0$ (resp. $i\gg 0$).
The \emph{Hilbert series} of a locally finite bounded-below graded vector space $M=\bigoplus_iM_i$ is
\[
  H_M(t)=\sum_i(\dim_\kk M_i)t^i.
\]

Let $R=\bigoplus_{i\geq0}R_i$ be an $\mathbb N$-graded algebra and $R^{\op}$ be the opposite ring of $R$.  
If $R_0=\kk$, then $R$ is called \emph{connected graded}. 
A graded $R$-module will always mean a right $R$-module.
The left $R$-modules can be regarded as $R^{\op}$-modules.
For any graded $A$-modules $M$ and $N$, let $\gHom_R(M,N)$ denote the graded Hom-set.
Its $i$-th graded Ext-group is denoted by $\gExt_R^i(M,N)$.

If $R$ is noetherian and $M$ is a finitely generated graded $R$-module, 
its Gelfand--Kirillov dimension (for short, GK-dimension) can be calculated from the cumulative
growth of its homogeneous components \cite[p.~1594]{Stephenson-Zhang}, \cite[Lemma~6.1(b)]{Krause-Lenagan}:
\[
  \GKdim M=\limsup_{N\to\infty}
  \frac{\log\bigl(\sum_{i\leq N}\dim_\kk M_i\bigr)}{\log N}.
\]
We use the standard facts about GK-dimension in
\cite{Krause-Lenagan,Stephenson-Zhang}.
And the \emph{grade} of $M$ is
\[
  j_R(M)=\inf\{i\mid \gExt_R^i(M,R)\ne0\}.
\]
The value is $\infty$ if $\gExt_R^i(M,R)=0$ for all $i$.  

When $R$ has finite GK-dimension, the
GK-Cohen--Macaulay condition below identifies the grade with the codimension detected by GK-dimension.  
This is a noncommutative analogue of the classical Cohen--Macaulay dimension formula; see \cite{Stafford-Zhang,BHZ-pertinency}.

\begin{definition}
\label[definition]{def:GK-Cohen-Macaulay}
A noetherian algebra of finite GK-dimension $n$ is
\emph{GK-Cohen--Macaulay} if
\[
  j_R(M)+\GKdim M=n
\]
for every nonzero finitely generated $R$-module $M$.
\end{definition}

The GK-Cohen--Macaulay property is closely tied to AS-regularity.  
All currently known AS-regular algebras are GK-Cohen--Macaulay, although this property is not part of the definition of AS-regularity.  
For an overview of AS-regular algebras and their homological properties, see \cite{Rogalski-AS-regular}.

\begin{definition}
\label[definition]{def:AS-regular}
A connected graded algebra $R$ is \emph{AS-Gorenstein} of dimension $d$ and
AS-index $\ell$ 
if it has finite injective dimension $d$ on both sides and
\[
  \gExt_R^i(\kk,R)\cong
  \begin{cases}
    0,&i\ne d,\\
    \kk(\ell),&i=d,
  \end{cases}
\]
together with the analogous condition over $R^{\op}$.  

If, in addition, $R$ has finite global dimension and finite GK-dimension, then $R$ is called \emph{AS-regular}.
\end{definition}

Noetherian PI AS-regular algebras enjoy substantially stronger properties: 
they are Auslander--regular, GK-Cohen--Macaulay, domains, maximal orders, and module-finite over their centers; 
the precise inputs needed from this theory will be recalled in Section~4 at the points of use, following \cite{Stafford-Zhang,Zhu}.

\subsection{Hopf actions on graded algebras}
In this paper, we follow \cite{Montgomery} for the basic knowledge and the standard conventions of Hopf algebras and Hopf actions.
Let $H$ be a finite-dimensional Hopf algebra. 
The comultiplication, the counit and the antipode of $H$ is denoted by $\Delta$, $\epsilon$ and $S$ respectively.

An \emph{$H$-module algebra} $R$ is a $\kk$-algebra and meanwhile an $H$-module satisfying
$h\rightharpoonup(rs)=(h_{(1)}\rightharpoonup r)(h_{(2)}\rightharpoonup s)$
and $h\rightharpoonup1=\varepsilon(h)1$.
An action on a graded algebra is \emph{homogeneous} if every $R_i$ is $H$-stable.  
It is \emph{inner faithful} if no nonzero Hopf ideal of $H$ annihilates $R$.

We assume $H$ is semisimple,
and fix the normalized integral $t\in H$ satisfying $\varepsilon(t)=1$.
The \emph{invariant subring} of the Hopf action is
$R^H=\{r\in R\mid h\rightharpoonup r=\varepsilon(h)r \text{ for all }h\in H\}$.
The \emph{smash product} $R\hsmash H$ is $R\otimes H$ as a vector space, with multiplication
$(r\hsmash h)(s\hsmash g)=r(h_{(1)}\rightharpoonup s)\hsmash h_{(2)}g$.

Set $B=R\hsmash H$, $e=1\hsmash t$, and $A=eBe$.
The \emph{Auslander map} is
\[
  \Phi:B\longrightarrow\End_A(Be)\cong\End_{R^H}(R),
  \qquad\Phi(r\hsmash h)(x)=r(h\rightharpoonup x).
\]
We say that the \emph{noncommutative Auslander theorem} holds for the $H$-action on $R$ if $\Phi$ is an isomorphism.  

Now let $R$ be a noetherian AS-Gorenstein algebra of injective dimension $d$ and AS-index $\ell$, 
and suppose that $H$ acts on $R$ homogeneously.  
The following definition of homological determinant \cite[Proposition~5.3(d)]{KKZ-Gorenstein} is based on the induced left $H$-action on the one-dimensional space $\gExt_R^d(\kk,R)\cong\kk(\ell)$.  
For any nonzero $\mathbf e\in\Ext_R^d(\kk,R)$, there is an algebra homomorphism
\[
  \eta':H\longrightarrow\kk
\]
determined by $h\rightharpoonup \mathbf e=\eta'(h)\mathbf e$ for every $h\in H$.

\begin{definition}
\label[definition]{def:homological-det}
The \emph{homological determinant} of the $H$-action on $R$ is
\[
  \hdet=\eta'\circ S:H\longrightarrow\kk.
\]
If $\hdet=\varepsilon$, then the homological determinant is called \emph{trivial}.
\end{definition}

The map $\eta'$, and hence $\hdet$, is independent of the choice of the basis element $e$.  
Since $S$ is the antipode, $\eta'\circ S$ is again a character. 

\subsection{Pertinency and homological smallness}

Let $H$ act homogeneously and inner faithfully on a noetherian locally finite graded algebra $R$ of finite GK-dimension.  
Retain the notation $B=R\hsmash H$, $e=1\hsmash t$, and $A=eBe$, and set $\bar{B}=B/BeB$.
We use the conventions $\GKdim 0=-\infty$ and $j_B(0)=\infty$.

\begin{definition}\cite[Definition~0.1 and~0.2]{BHZ-pertinency}
\label[definition]{def:pertinency-homological-smallness}
Keep the assumptions.
\begin{enumerate}
    \item The \emph{pertinency} of the Hopf action on $R$ is
\begin{equation*}
  p(R,H)=\GKdim R-\GKdim \bar{B}.
\end{equation*}
If $H=\kk G$, we write $p(R,G)$.
    \item The action is \emph{homologically small} if $j_B(\bar{B})\geq2$.
\end{enumerate}
\end{definition}
 
The following result of \cite[Theorem~0.3]{BHZ-pertinency} is the main tool to detect whether the Auslander morphism is an isomorphism in this paper, 
which construct a bridge from dimension estimates to Auslander isomorphisms.

\begin{theorem}\cite[Theorem~0.3]{BHZ-pertinency}
\label[theorem]{thm:BHZ-criterion}
Let $R$ be a noetherian connected graded GK-Cohen--Macaulay AS-regular algebra of GK-dimension at least two.  
Let $H$ be a finite-dimensional semisimple Hopf algebra acting on $R$ homogeneously and inner faithfully.  
Then the following conditions are equivalent:
\begin{enumerate}[label=\textup{(\arabic*)}]
\item $p(R,H)\geq2$;
\item the $H$-action is homologically small;
\item the Auslander map $R\hsmash H\longrightarrow\gEnd_{R^H}(R)$ is an
  isomorphism.
\end{enumerate}
\end{theorem}

\section{Finite group actions on (Koszul) AS-regular algebras}

Throughout this section, $\kk$ is a field of characteristic zero, $R$ is a noetherian connected graded $\kk$-algebra with
$d:=\gldim R<\infty$ and $n:=\GKdim R<\infty$, 
and $G$ is a nontrivial
finite group acting faithfully on $R$ by graded
automorphisms.  
Hence the group algebra $\kk G$ is semisimple.  

\subsection{The rationality of the trace series}
In this subsection, we recall the graded trace, the reflection number and some related concepts introduced in \cite{BHZ-pertinency,Jing-Zhang}. 
According to \cite{Jing-Zhang} (see also \cite[Section~1]{KKZ-rigidity}),
the assumptions of this section yields the required rationality of the graded trace, rather than imposed.

\begin{definition}
\label[definition]{def:graded-trace}
Let $M=\bigoplus_{j\in\mathbb Z}M_j$ be a locally finite graded vector space that is bounded-below, 
and let $g$ be a degree-preserving linear transformation of $M$.  
The \emph{graded trace} of $g$ is
\[
  \Tr_M(g,t)=\sum_j\tr(g|_{M_j})t^j.
\]
\end{definition}

When $g=1$, $\Tr_M(1,t)$ is exactly the Hilbert series $H_M(t)$ of $M$.

If the graded trace represents a nonzero rational function $f(t)$, write $\ord_{t=1}f(t)$ for its \emph{pole order} at $t=1$;  
the order is zero if $f$ is regular there, and we set $\ord_{t=1}0=-\infty$.

\begin{definition}
\label[definition]{def:reflection-number}
For $1\ne g\in G$,  the \emph{reflection number} of $g$ is
\[
  r_R(g)=n-\ord_{t=1}\Tr_R(g,t),
\]
and the \emph{reflection number} of the action is
\[
  r(R,G)=\min_{1\ne g\in G}r_R(g)
  =n-\max_{1\ne g\in G}\ord_{t=1}\Tr_R(g,t).
\]
An element $g$ is a \emph{quasi-reflection} if $r_R(g)=1$, and $G$ is
\emph{conventionally small} if $r(R,G)\geq2$.  
\end{definition}

We regard a graded left $R\hsmash \kk G$-module as a graded left $R$-module $M$ equipped with a compatible $G$-action, so that $g(rm)=g(r)g(m)$.
The following proposition is already due to Jing--Zhang \cite[Theorem~2.3]{Jing-Zhang}.

\begin{proposition}
\label[proposition]{prop:trace-factorization}
Keep the assumptions as above.
\begin{enumerate}
    \item For every $g\in G$, there is a polynomial $p_g(t)$ with $p_g(0)=1$ such that
    \[
    \Tr_R(g,t)=p_g(t)^{-1}.
    \]
    \item For every finitely generated graded left $R\hsmash \kk G$-module $M$ and every $g\in G$, there is a Laurent polynomial $q_{M,g}(t)\in\kk[t,t^{-1}]$ such that
    \begin{equation}\label{eq:trace-factorization}
    \Tr_M(g,t)=\Tr_R(g,t)q_{M,g}(t).
    \end{equation}
\end{enumerate}
Moreover, all the trace series in \eqref{eq:trace-factorization} are rational
functions.
\end{proposition}

\begin{proof}
(1) This is \cite[Theorem~2.3(4)]{Jing-Zhang}.

(2) 
Since $H$ is finite-dimensional, the smash product $R\hsmash \kk G$ is finitely generated as a left $R$-module. 
It follows that $M$ is a finitely generated graded left $R$-module.
Then \cite[Theorem~2.3 (1)]{Jing-Zhang} shows that $\Tr_M(g,t)=\Tr_R(g,t)q_{M,g}(t)$ for some $q_{M,g}(t)\in\kk[t,t^{-1}]$.
By (1), $\Tr_R(g,t)$ is rational, and thus so is $\Tr_M(g,t)$.
\end{proof}

\begin{corollary}
\label[corollary]{cor:Hilbert-rational}
Keep the assumptions as above.
\begin{enumerate}
    \item $H_R(t)=p(t)^{-1}$ for some $p(t)\in\mathbb Z[t]$ with $p(0)=1$.
    \item For every finitely generated graded left $A$-module $M$,
    \[
    H_M(t)=H_R(t)q_M(t)
    \]
    for a Laurent polynomial $q_M(t)\in\mathbb Z[t,t^{-1}]$.  
    \item $H_R(t)$ and $H_M(t)$ are rational.
\end{enumerate}
\end{corollary}

\begin{proof}
Consider the trivial group $G=\{\id_R\}$ generated by the identity automorphism of $R$. 
Every graded left $R$-module $M$ can be regarded as an $R\hsmash \kk G$-module. 
Then \Cref{prop:trace-factorization} applies.
For simplicity, write $1=\id_R$.
It is clear that $\Tr_R(1,t)=H_R(t)$ and $\Tr_M(1,t)=H_M(t)$.
By the proof of \cite[Theorem~2.3]{Jing-Zhang}, 
one can see that $p_1(t)\in\mathbb Z[t]$ and $q_{M,1}(t)\in \mathbb Z[t,t^{-1}]$.
So the results hold.
\end{proof}

The argument above shows that finite global dimension already suffices to give the rationality under the standing noetherian connected graded hypotheses. 
Koszulity is therefore absent from the proof of the pertinency--reflection inequality.

\subsection{The pertinency--reflection inequality}
Next lemma is required to prove the pertinency--reflection inequality \Cref{thm:pertinency-reflection}.
\begin{lemma}\cite[Corollary~2.2]{Stephenson-Zhang}
\label[lemma]{lem:pole-GK}
Let $R$ be a noetherian connected graded algebra, and let $M$ be a finitely generated graded $R$-module with finite GK-dimension.
Suppose $H_M(t) = t^l \cdot \frac{q(t)}{p(t)}$ with $q(t) , p(t) \in \mathbb{Z}[t]$, and $p(t)$ and $q(t)$ relatively prime.
If $p(0) = 1$, then
\[
  \GKdim M = \ord_{t=1}H_M(t).
\]
\end{lemma}

For convenience, put $B=R\hsmash\kk G$, $e=|G|^{-1}\sum_{g\in G}(1\hsmash g)$, and $\bar{B}=B/BeB$.
Then the Hilbert series of $\bar{B}$ can be calculated as follows.

\begin{lemma}
\label[lemma]{lem:no-invariants}
Give $\bar{B}$ the graded $G$-action
$g\cdot\overline b=(1\hsmash g)\overline b$.
Then $\bar{B}^G=0$, and
\begin{equation}
  H_{\bar{B}}(t)=-\sum_{1\ne g\in G}\Tr_{\bar{B}}(g,t).
  \label{eq:character-average}
\end{equation}
\end{lemma}

\begin{proof}
On the one hand, since $e\in BeB$, left multiplication by $e$ on $\bar{B}$ is zero.  
On the other hand, 
\[
  e\bar{B}=\frac1{|G|}\sum_{g\in G}g\cdot \bar{B}=\bar{B}^G.
\]
So $\bar{B}^G=0$. 
Taking traces yields
\[
  \sum_{g\in G}\tr(g|_{\bar{B}_j})=0.
\]
Moving the identity term to the other side and summing over $j$, one obtains
\[
  -\sum_{1\ne g\in G}\Tr_{\bar{B}}(g,t) =  \Tr_{\bar{B}}(1,t) = H_{\bar{B}}(t).
  \qedhere
\]
\end{proof}

Now we give the first main result of this paper.

\begin{theorem}
\label[theorem]{thm:pertinency-reflection}
Let $R$ be a noetherian connected graded $\kk$-algebra of finite global dimension and finite
GK-dimension, 
and let $G$ be a nontrivial finite group acting faithfully by graded automorphisms.  
Then
\[
  p(R,G)\geq r(R,G).
\]
\end{theorem}

\begin{proof}
If $\bar{B}=0$, then $p(R,G)=\infty$ and there is nothing to prove.
Suppose $\bar{B}\ne0$.
Then $H_{\bar{B}}(t) = H_R(t) q_{\bar{B}}(t)$ with $q_{\bar{B}}(t) \in \mathbb{Z}[t, t^{-1}]$ by \Cref{cor:Hilbert-rational}.
Write $q_{\bar{B}}(t)=t^lq(t)$ where $q(t)\in \mathbb Z[t]$ and $q(0)\neq 0$.
By \Cref{cor:Hilbert-rational}, there exists a polynomial $p(t) \in \mathbb{Z}[t]$ with $p(0) = 1$ such that $H_R(t) = p(t)^{-1}$.
Let $r(t) \in \mathbb{Z}[t]$ be the greatest common divisor of $p(t)$ and $q(t)$. 
Since $p(0) = 1$ and $p(t)\in \mathbb Z[t]$, it follows that $r(0) = \pm 1$. 
Without loss of generality, assume $r(0) = 1$ (if $r(0) = -1$, replace $r(t)$ by $-r(t)$). 
Then $P(t) := \frac{p(t)}{r(t)} \in \mathbb{Z}[t]$ and $Q(t):= \frac{q(t)}{r(t)} \in \mathbb{Z}[t]$ are relatively prime, and $P(0) = 1$.
Then
\[
H_{\bar{B}}(t) = H_R(t) q_{\bar{B}}(t)=p(t)^{-1}q_{\bar{B}}(t)=t^l \cdot \frac{q(t)}{p(t)}=t^l \cdot \frac{Q(t)}{P(t)}.
\]
Since $\bar{B}$ is a quotient of
the finite free left $R$-module $B$,
it is finitely generated as a graded $R$-module. 
Hence \Cref{lem:pole-GK} yields that 
\[\GKdim \bar{B} =\ord_{t=1}H_{\bar{B}}(t).\]
For each $1\ne g\in G$, \Cref{prop:trace-factorization} shows that
$
  \Tr_{\bar{B}}(g,t)=\Tr_R(g,t)q_{\bar{B},g}(t),
$
for some $q_{\bar{B},g}(t)\in\kk[t,t^{-1}]$.
Multiplication by a Laurent polynomial cannot increase the pole order at
$t=1$, so
\[
  \ord_{t=1}\Tr_{\bar{B}}(g,t)
  \leq\ord_{t=1}\Tr_R(g,t).
\]
Together with \eqref{eq:character-average}, one obtains
\begin{align*}
  \GKdim \bar{B}
  &=\ord_{t=1}H_{\bar{B}}(t)\\
  &\leq\max_{1\ne g\in G}\ord_{t=1}\Tr_{\bar{B}}(g,t)\\
  &\leq\max_{1\ne g\in G}\ord_{t=1}\Tr_R(g,t)\\
  &=n-r(R,G).
\end{align*}
By the definition of pertinency,
\[
  p(R,G)=n-\GKdim \bar{B}\geq r(R,G).
\qedhere
\]
\end{proof}

\begin{remark} 
The same argument as in the proof of \Cref{thm:pertinency-reflection} shows that
if a finitely generated graded $R\hsmash\kk G$-module $M$ is annihilated by the averaging idempotent $e$, then
\[
  \GKdim M\leq
  \max_{1\ne g\in G}\ord_{t=1}\Tr_R(g,t).
\]
\end{remark}

\subsection{Consequences for the Auslander map}

The first consequence of \Cref{thm:pertinency-reflection} is formulated directly in terms of conventional smallness and does not require Koszulity.

\begin{corollary}
\label[corollary]{cor:small-Auslander}
Suppose, in addition to the hypotheses of \Cref{thm:pertinency-reflection}, that $R$ is a noetherian GK-Cohen--Macaulay AS-regular algebra of GK-dimension at least two.  
If $r(R,G)\geq2$, then
\[
  R\hsmash\kk G\xrightarrow{\ \sim\ }\gEnd_{R^G}(R).
\]
\end{corollary}

\begin{proof}
It follows from \Cref{thm:pertinency-reflection} that $p(R,G)\geq r(R,G)\geq2$.  
The desired isomorphism now follows from \Cref{thm:BHZ-criterion}.
\end{proof}

To derive the corresponding statement from trivial homological determinant, 
we use the following standard fact from quasi-reflection theory; 
see \cite[Definition~0.8 and the discussion following Conjecture~0.9]{BHZ-pertinency} 
and \cite[Section~2]{KKZ-rigidity}.  
Although this result is well known, we could not find a proof in the cited references.
We therefore include a short proof for the reader's convenience.

\begin{lemma}
\label[lemma]{lem:quasi-reflection-trace}
Let $R$ be a noetherian Koszul GK-Cohen--Macaulay AS-regular $\kk$-algebra of GK-dimension $n$, 
and let $g$ be a graded automorphism of $R$ with finite order. 
If $g$ is a quasi-reflection, then there is a scalar $\xi\in\kk^\times$ with $\xi\ne1$ such that
\begin{equation}
  \Tr_R(g,t)=
  \frac{1}{(1-t)^{n-1}(1-\xi t)}.
  \label{eq:quasi-reflection-trace}
\end{equation}
Moreover, $\hdet(g)=\xi$.  
In particular, the homological determinant of a quasi-reflection is not trivial.
\end{lemma}

\begin{proof}
Let $d=\gldim R$.  
Since $R$ is AS-regular of dimension $d$, one has $j_R(\kk)=d$.  
Since $R$ is GK-Cohen--Macaulay, 
\[
  d=j_R(\kk)=\GKdim R=n.
\]

Let $V=R_1$ and $R=T(V)/(I)$, where $I\subseteq V\otimes V$.  
If $g_1=g|_V$, define the transpose map
\[
  g^*:V^*\to V^*,
  \quad (g^*f)(v)=f(g_1v)
\]
where $f\in V^*,\ v\in V$.
Since $g_1^{\otimes2}(I)=I$, the map $(g^*)^{\otimes2}$ preserves
$I^\perp\subseteq V^*\otimes V^*$.  It therefore extends multiplicatively
to a graded automorphism, again denoted $g^*$, of
\[
  E:=R^!=T(V^*)/(I^\perp).
\]
Explicitly, for a class represented by
$f_1\otimes\cdots\otimes f_i$,
\[
  g^*[f_1\otimes\cdots\otimes f_i]
  =[f_1\circ g_1\otimes\cdots\otimes f_i\circ g_1].
\]

The algebra $E$ is a finite-dimensional graded Frobenius algebra, concentrated in degrees $0,\ldots,n$, with $E_0=\kk$ and $\dim_\kk E_n=1$, 
see \cite{Smith-elliptic,LPWZ-Koszul}.  
The $i$-th term of the Koszul resolution of $\kk$ has the form $R(-i)\otimes E_i^*$, see \cite{BGS-Koszul}.  
The action of $g$ on $E_i^*$ is dual to $g^*|_{E_i}$.  
Hence $\operatorname{tr}(g|_{E_i^*})=\operatorname{tr}(g^*|_{E_i})$.
Let $g$ acts on $R(-i)\otimes E_i^*$ diagonally.
Then the Koszul resolution of $\kk$ is a $g$-equivariant resolution.
By taking the alternating sum of graded traces in this resolution, one obtains
\[
  1=\Tr_\kk(g,t)
   =\Tr_R(g,t)\sum_{i=0}^n(-t)^i
      \operatorname{tr}(g^*|_{E_i}).
\]
Hence
\begin{equation}
  \Tr_R(g,t)\Tr_E(g^*,-t)=1.
  \label{eq:equivariant-Koszul-trace}
\end{equation}
Set $p_g(t)=\Tr_E(g^*,-t)$.  
The polynomial $p_g(t)$ has constant term $1$.
It has degree $n$ because $g^*$ acts invertibly on the one-dimensional space $E_n$, so the coefficient of $t^n$ is nonzero.

Since $g$ is a quasi-reflection, the pole of $\Tr_R(g,t)$ at $t=1$ has pole order $n-1$.  
By \eqref{eq:equivariant-Koszul-trace}, 
the degree and the constant term of $p_g(t)$ force
\[
  p_g(t)=(1-t)^{n-1}(1-\xi t)
\]
for a unique $\xi\in\kk^\times$; 
the multiplicity is exactly $n-1$, 
so $\xi\ne1$.  
Substitution into \eqref{eq:equivariant-Koszul-trace} proves \eqref{eq:quasi-reflection-trace}.

Finally, the coefficient of $t^n$ in $p_g(t)$ is $(-1)^n\xi$.  
Hence $g^*$ acts on the one-dimensional top component $E_n$ by the scalar $\xi$. 
It follows from \cite[Proposition~5.3(d)]{KKZ-Gorenstein} and \Cref{def:homological-det} that $\hdet(g)=\xi\ne1$. 
\end{proof}

It is ready to prove that the noncommutative Auslander theorem holds for the group action on a noetherian Koszul GK-Cohen--Macaulay AS-regular $\kk$-algebra once the homological determinant is trivial.

\begin{corollary}
\label[corollary]{cor:hdet-group-Auslander}
Let $R$ be a noetherian Koszul GK-Cohen--Macaulay AS-regular $\kk$-algebra of GK-dimension at least two.  
Let $G$ be a finite group acting faithfully by graded automorphisms.  
If the action has trivial homological determinant, then
\[
  R\hsmash\kk G\xrightarrow{\ \sim\ }\gEnd_{R^G}(R).
\]
\end{corollary}

\begin{proof}
If $G$ contained a quasi-reflection $g$, then
\Cref{lem:quasi-reflection-trace} would imply $\hdet(g)\ne1$, contradicting the triviality of the homological determinant.
Hence $r(R,G)\geq2$, and
\Cref{cor:small-Auslander} applies.
\end{proof}

\section{Semisimple Hopf actions on PI AS-regular algebras}

We use the following hypotheses in this section, imposing \ref{H-hdet} only when explicitly stated:
\begin{enumerate}[label=\textup{(H\arabic*)}]
\item \label{H-R}
  $R$ is a noetherian PI AS-regular $\kk$-algebra of global dimension $d$;
\item \label{H-Hopf}
  $H$ is a finite-dimensional semisimple Hopf algebra with normalized
  integral $t$;
\item \label{H-action}
  $H$ acts on $R$ homogeneously and inner faithfully;
\item \label{H-hdet}
  the action has trivial homological determinant, $\hdet=\varepsilon$.
\end{enumerate}

The two main results of this section correspond to \Cref{thm:intro-B}\ref{item:intro-B-prime} and \Cref{thm:intro-B}\ref{item:intro-B-Auslander}.
Under hypotheses \ref{H-R}--\ref{H-action}, \Cref{prop:B-prime} shows that $R\hsmash H$ is prime, with no condition on the homological determinant.
Under the additional hypothesis \ref{H-hdet}, \Cref{thm:PI-Hopf-Auslander} establishes the Auslander isomorphism $R\hsmash H\cong\gEnd_{R^H}(R)$.

\subsection{Homological homogeneity and primeness of the smash product}
In this subsection, we work under hypotheses \ref{H-R}--\ref{H-action} and prove primeness by studying the homological properties and central idempotents of the smash product.
As before, set $B=R\hsmash H$.

By Stafford--Zhang \cite{Stafford-Zhang}, a noetherian PI AS-regular algebra $R$ is Auslander--regular and GK-Cohen--Macaulay, 
is a domain and a maximal order, 
and is module-finite over its center.  
In particular,
\begin{equation}
  j_R(M)+\GKdim_RM=d
  \label{eq:R-CM-PI}
\end{equation}
for every nonzero finitely generated right $R$-module $M$.

Recall that a ring extension $R\subseteq B$ is called \emph{Frobenius}, if ${}_RB$ is finitely generated projective and there is an isomorphism of $B$-$R$-bimodules: $B\to \Hom_{R^{\op}}(B,R)$.
Next lemma is well-known, but a suitable reference is not located.
So we give a short proof for the reader's convenience.

\begin{lemma}
\label[lemma]{lem:Frobenius-ext}
Let $H$ be a finite-dimensional Hopf algebra acting on a $\kk$-algebra $R$, and put $B=R\hsmash H$.  
Then the extension $R\subseteq B$ is a Frobenius extension.
\end{lemma}

\begin{proof}
Choose a nonzero integral $\lambda\in H^*$ satisfying $h_{(1)}\lambda(h_{(2)})=\lambda(h)1_H$
for $h\in H$.
Since every finite-dimensional Hopf algebra is a Frobenius algebra,
$\lambda$ is a Frobenius functional on $H$.  

Define
  $\mathcal E:B\longrightarrow R,\,
  \mathcal E(r\hsmash h)=r\lambda(h)$.
Then $\mathcal E$ is an $R$-$R$-bimodule map.  
Consider the map
\[
  \phi:{}_B B_R
  \longrightarrow
  {}_B\Hom_{R^{\op}}({}_R B,{}_R R)_R,
  \qquad
  \phi(b)(x)=\mathcal E(xb).
\]
The $R$-bilinearity of $\mathcal E$ shows that $\phi$ is a $B$--$R$-bimodule homomorphism.

Since $B$ is a finitely generated left free $R$-module,
it remains to prove that $\phi$ is bijective.  Since ${}_R B\cong R\otimes H$, it follows that
$\Hom_R({}_R B,{}_R R)\cong\Hom_{\kk}(H,R)$.
Under this identification, for $a\in R$ and $h,k\in H$,
\begin{align*}
  \phi(a\hsmash h)(k)
  &=
  \mathcal E\bigl((1\hsmash k)(a\hsmash h)\bigr) \\
  &=
  (k_{(1)}\rightharpoonup a)
  \lambda(k_{(2)}h).
\end{align*}

Define
$\theta:R\otimes H\longrightarrow\Hom_{\kk}(H,R),\,
\theta(a\otimes h)(k)=a\lambda(kh)$.
Because $\lambda$ is a Frobenius functional on $H$, the map $\theta$ is an isomorphism.  
Also define
\[
  \psi:\Hom_{\kk}(H,R)\longrightarrow\Hom_{\kk}(H,R),
  \qquad
  (\psi(F))(h)=h_{(1)}\rightharpoonup F(h_{(2)}).
\]
This map is invertible, with inverse
$(\psi^{-1}(F))(h)=S(h_{(1)})\rightharpoonup F(h_{(2)})$.
The preceding formula for $\phi$ shows that, under the vector-space
identification $B\cong R\otimes H$,
\[
  \phi=\psi\circ\theta.
\]
Hence $\phi$ is an isomorphism,
and $R\subseteq R\hsmash H$ is a Frobenius extension.
\end{proof}

The following proposition is in fact proved in \cite{Zhu}, and it is a direct implication of Frobenius extension.

\begin{proposition}
\label[proposition]{prop:B-Aus-reg-GK-CM}
Keep hypotheses \ref{H-R}--\ref{H-action}.
The smash product $B$ is noetherian affine PI Auslander-regular of dimension $d$ and GK-Cohen--Macaulay.
\end{proposition}

\begin{proof}
Because $H$ is finite-dimensional and its antipode is bijective, 
$B$ is finitely generated and free over $R$ on both sides.  
Thus $B$ is affine and noetherian. 
Left multiplication defines an injective algebra homomorphism $B\hookrightarrow\End_{R^{\op}}(B_R)$.
The right $R$-module $B_R$ is finitely generated and free, so $\End_{R^{\op}}(B_R)$ is a matrix ring over $R^{\op}$.  
It is PI, and hence so is $B$.

Since the extension $R\subseteq B=R\hsmash H$ is Frobenius, it follows from \cite[Section~5.4]{Ardakov-Brown} that
\begin{equation}
  j_B(M)=j_R(M)
  \label{eq:Frobenius-grade}
\end{equation}
for every finitely generated $B$-module $M$, 
and $B$ is Auslander--Gorenstein.
Moreover, by \cite{Liu}, one obtains $\gldim B=\gldim R=d$.
Hence $B$ is also Auslander regular.
Combining equations \eqref{eq:R-CM-PI} and \eqref{eq:Frobenius-grade}, $B$ is GK-Cohen--Macaulay.
\end{proof}

We next study the homological homogeneity of $B$.

\begin{lemma}
\label[lemma]{lem:B-homologically-homogeneous}
Keep hypotheses \ref{H-R}--\ref{H-action}. 
Then every simple left or right $B$-module has projective dimension $d$.
\end{lemma}
\begin{proof}
Let $S$ be a simple $B$-module.
Then $S$ is finite-dimensional over $\kk$ by \cite[Theorem~13.10.3]{McConnell-Robson}.
Consequently $\GKdim_RS=0$.
Combining equations \eqref{eq:R-CM-PI} and \eqref{eq:Frobenius-grade}, we obtain
\[
  j_B(S)=j_R(S)=d.
\]
It follows that $\gExt_B^d(S,B)\ne0$ and therefore $\pd_BS\geq d$.
On the other hand, $\gldim B=\gldim R=d$ yields the reverse inequality, whence $\pd_BS=d$.
The same argument applied to $B^{\op}$ shows that every simple left $B$-module has projective dimension $d$.
\end{proof}

By \Cref{lem:B-homologically-homogeneous}, $B$ is a homologically homogeneous ring in the sense of \cite{Stafford-Zhang}.
Hence, next proposition follows immediately from \cite[Theorem~5.6~(i) and~(iv)]{Stafford-Zhang} (see also \cite[Theorem~5.3]{Brown-Hajarnavis}).

\begin{proposition}
\label[proposition]{prop:B-homologically-homogeneous}
Keep hypotheses \ref{H-R}--\ref{H-action}. Then
\begin{enumerate}
  \item $B$ is module-finite over its center $Z(B)$.
  \item $B$ is a direct product of prime rings.
\end{enumerate}
\end{proposition}

Next lemma follows from the inner faithfulness of the $H$-action and it is useful to prove the primeness of the smash product $B$.

\begin{lemma}
\label[lemma]{lem:tensor-generation}
Let $W\subseteq R_{\geqslant 1}$ be a finite-dimensional graded $H$-stable subspace
such that it generates $R$ as an algebra.
Then every simple $H$-module is isomorphic to a direct summand of $W^{\otimes m}$ for some $m\geq1$.
\end{lemma}

\begin{proof}
The existence of $W$ follows from that $R$ is a finitely generated $\kk$-algebra and the $H$-action is homogeneous.
Let $I$ be a Hopf ideal contained in $\Ann_H(W)$. 
Since $\Delta(I)\subseteq I\otimes H+H\otimes I$, 
it follows that $IW^{\otimes m}=0$ for all $m\geq1$.
Hence the tensor algebra $T(W)$ and $R$ is annihilated by $I$.  
Since $H$-action on $R$ is inner faithful, $I=0$.
Thus $\Ann_H(W)$ contains no nonzero Hopf ideal.  
It follows from \cite[Corollary~10]{Passman-Quinn} that 
every simple $H$-module is isomorphic to a submodule of $W^{\otimes m}$ for some $m\geq1$.  
Since $H$ is semisimple, this submodule is a direct summand of $W^{\otimes m}$.
\end{proof}

We next locate central idempotents of the smash product.

\begin{lemma}
\label[lemma]{lem:central-idempotent-degree-zero}
Every central idempotent of $B$ lies in $B_0=H$.
\end{lemma}

\begin{proof}
Let $q\in Z(B)$ with $q^2=q$, and write $q=q_0+q_1+q_2+\cdots$, where $q_i\in B_i=R_i\otimes H$.
Each homogeneous component $q_i$ is central because $q$ is central and $B$ is graded.  
Comparing the degree-zero part of $q^2=q$, we have $q_0^2=q_0$.  
If $m>0$ is the least index with $q_m\ne0$, the degree-$m$ part of $q^2=q$ is
\[
  q_0q_m+q_mq_0=q_m.
\]
Since $q_0$ and $q_m$ commute,
\[
  (2q_0-1)q_m=0.
\]
But $(2q_0-1)^2=1$, so $q_m=0$, a contradiction.  Hence $q=q_0\in H$.
\end{proof}

We now prove the primeness assertion in \Cref{thm:intro-B}\ref{item:intro-B-prime} by showing that the smash product has only one prime component.

\begin{theorem}
\label[theorem]{prop:B-prime}
Under hypotheses \ref{H-R}--\ref{H-action}, the smash product $B=R\hsmash H$ is prime.  
\end{theorem}

\begin{proof}
By \Cref{prop:B-homologically-homogeneous}, 
\[
  B\cong B_1\times\cdots\times B_s
\]
for prime rings $B_i$.
It is enough to show that $B$ has no nontrivial central idempotent.

Let $q\in Z(B)$ be a central idempotent.  
It follows from \Cref{lem:central-idempotent-degree-zero} that $q\in Z(H)$.  
Since $H$ is semisimple, $q$ acts on every simple $H$-module either as zero or as the identity.  
Let $\mcI=\{[V]\in\Irr(H)\mid q|_V=\id_V\}$.

For a left $H$-module $V$, the induced $B$-module is $B\otimes_HV\cong R\otimes V$, with diagonal $H$-action.  
Since $q$ is central in $B$, for $r\in R$ and $v\in V$,
\begin{align*}
  q\rightharpoonup(r\otimes v)
  &=(1\hsmash q)(r\hsmash1)\otimes_Hv\\
  &=(r\hsmash1)(1\hsmash q)\otimes_Hv
   =r\otimes qv.
\end{align*}
The left side is the diagonal action on $R\otimes V$, while the right side acts only on $V$.  
Let $W$ be the $H$-stable subspace in \Cref{lem:tensor-generation}.
If $[V]\in \mcI$, then $q$ acts on $W\otimes V$ as the identity;
hence every simple $H$-submodule of $W\otimes V$ lies in $\mcI$.
If $[V]\notin \mcI$, then $q$ acts on $W\otimes V$ as zero;
hence every simple $H$-submodule of $W\otimes V$ lies in the complement of $\mcI$.
This shows that both $\mcI$ and its complement are closed under tensoring with $W$.

If the trivial module $\kk$ lies in $\mcI$, then applying $W\otimes-$ to $\kk$ repetitively yields that every $W^{\otimes m}$ lies in $\mcI$. 
Consequently, $q$ acts as the identity on every $W^{\otimes m}$. 
By \Cref{lem:tensor-generation}, it acts as the identity on every simple $H$-module, whence $q=1$.
If the trivial module does not lie in $\mcI$, the same argument shows that $q$ acts as zero
on every simple module, so $q=0$.
Therefore $B$ has no nontrivial central idempotent, the product decomposition has one factor, and $B$ is prime.
\end{proof}

As a consequence of primeness, the Auslander map is injective under the same hypotheses, without any condition on the homological determinant.

\begin{corollary}
\label[corollary]{cor:Phi-injective}
Under hypotheses \ref{H-R}--\ref{H-action}, the Auslander map $\Phi:B\to\gEnd_A(Be)$ is injective, where $e=1\hsmash t$.
\end{corollary}

\begin{proof}
The ring $R$ is a noetherian domain and $H$ is semisimple.  
It follows from \cite[Lemma~1.16]{Zhu} that $R\hsmash H$ is prime
if and only if the Auslander map is injective; see
also \cite{BCF,Skryabin-invariants}.  
The injectivity of the Auslander map now follows from \Cref{prop:B-prime}.
\end{proof}

\subsection{The noncommutative Auslander theorem for the PI case}
Let $e=1\hsmash t$ and $A=eBe$.
Besides the Auslander map $\Phi:B\longrightarrow\gEnd_A(Be),\,\Phi(b)(x)=bx,$
consider
\begin{align}
  \nu:eB&\longrightarrow\gHom_A(Be,A),
  &\nu(y)(x)&=yx,
  \\
  \gamma:Be\otimes_A\gHom_A(Be,A)&\longrightarrow\gEnd_A(Be),
  &\gamma(x\otimes f)(u)&=x f(u).
  \label{eq:gamma-map}
\end{align}
The second map is the evaluation map.  
We will use the following criterion.  It is purely ring-theoretic and is
independent of hypotheses \ref{H-R}--\ref{H-hdet}.  In the present setting,
condition~(a) follows from hypotheses \ref{H-R}--\ref{H-action},
condition~(b) uses all four hypotheses, and condition~(c) follows already
from hypotheses \ref{H-R}--\ref{H-action}.

\begin{theorem}
\label[theorem]{thm:Morita-criterion}
Let $B$ be a noetherian Auslander--Gorenstein algebra and let $e\in B$ be an idempotent.  
Let $A=eBe$ and define $\Phi$, $\nu$, and $\gamma$ as above.  
Consider the following conditions:
\begin{enumerate}[label=\textup{(\alph*)}]
\item $\Phi:B\to\gEnd_A(Be)$ is injective;
\item $\nu:eB\to\gHom_A(Be,A)$ is an isomorphism;
\item $j_B(\coker\gamma)\geq2$.
\end{enumerate}
Then $\textup{(a)}$, $\textup{(b)}$, $\textup{(c)}$ hold if and only if $\Phi$ is an isomorphism.
\end{theorem}

\begin{proof}
This is \cite[Theorem~1.7]{Zhu}, based on the Morita context developed by Buchweitz \cite{Buchweitz}.  
\end{proof}

Condition (a) has been already proved in \Cref{cor:Phi-injective}.
Condition (b) is exactly where trivial homological determinant enters, and it is proved by the second author.

\begin{lemma}[{\cite[Lemma~1.15]{Zhu}}]
\label[lemma]{lem:nu-isomorphism}
Under hypotheses \ref{H-R}--\ref{H-hdet}, multiplication induces an isomorphism of
$A$--$B$-bimodules
\[
  \nu:eB\xrightarrow{\ \sim\ }\gHom_A(Be,A).
\]
\end{lemma}

\begin{proof}
The proof of \cite[Lemma~1.15]{Zhu} applies over an arbitrary base field.
\end{proof}

To prove condition (c), we need more about homologically homogeneous rings.
The next theorem is \cite[Theorem~2.3]{Stafford-VdB}.
Although \cite[Theorem~2.3]{Stafford-VdB} is stated over an algebraically closed field, its proof only requires that $\kk$ have characteristic zero.

\begin{theorem}[{\cite[Theorem~2.3]{Stafford-VdB}}]
\label[theorem]{thm:tame-order-structure}
Let $\kk$ be a field of characteristic zero, and let $C$ be a prime affine noetherian PI $\kk$-algebra.  
Suppose that $\gldim C=d<\infty$ and that every
simple left or right $C$-module has projective dimension $d$.
Let $Z_C$ be the center of $C$. Then:
\begin{enumerate}
  \item $Z_C$ is an affine Cohen--Macaulay normal domain;
  \item $C$ is module-finite over $Z_C$, and
        $\dim Z_C=\GKdim C=d$;
  \item $C_{\mathfrak p}$ is hereditary for every
        $\mathfrak p\in\Spec Z_C$ with
        $\htp\mathfrak p\leq1$.
\end{enumerate}
\end{theorem}

Under hypotheses \ref{H-R}--\ref{H-action},
\Cref{prop:B-Aus-reg-GK-CM}, \Cref{lem:B-homologically-homogeneous}, \Cref{prop:B-prime} show that
$B$ satisfies the conditions in \Cref{thm:tame-order-structure}. 
 
Set $Z=Z(B)$.
Then $Z$ can be regarded as a central subring of algebra $A$.

\begin{lemma}
\label[lemma]{lem:center-embedding}
Under hypotheses \ref{H-R}--\ref{H-action}, the map $Z\to A=eBe,\, z\mapsto ze$, is an injective ring homomorphism such that the image lies in the center $Z(A)$ of $A$.  
Consequently, $A$, $Be$, and $eB$ are finitely generated $Z$-modules.
\end{lemma}

\begin{proof}
If $ze=0$, then $zBe=Bze=0$.
The ring $B$ is prime and $e \ne 0$, so $z=0$.  
Thus the map is injective.  
By \Cref{prop:B-homologically-homogeneous}, $B$ is module-finite over the noetherian ring $Z$.  
It follows that $A$, $Be$, and $eB$ are finite over $Z$.
\end{proof}

To utilize the hereditary of $B$, we need the following lemma, which is independent of hypotheses \ref{H-R}--\ref{H-hdet}.

\begin{lemma}
\label[lemma]{lem:corner-torsionless}
Let $\Lambda$ be a ring and let $e$ be an idempotent of $\Lambda$.
\begin{enumerate}
    \item If $\Lambda e\Lambda$ is a finitely generated right $\Lambda$-module, then $\Lambda e$ is a finitely generated right $e\Lambda e$-module.
    \item Moreover, if $\Lambda e\Lambda$ is a finitely generated projective right $\Lambda$-module, then $\Lambda e$ is a finitely generated projective right $e\Lambda e$-module.
\end{enumerate}
\end{lemma}
\begin{proof}
(1) Since $\Lambda e\Lambda$ is finitely generated, there exist
$x_i,y_i\in\Lambda$ such that
$\Lambda e\Lambda=\sum_{i=1}^n x_i e y_i\Lambda$.
For any $x \in \Lambda$, we have $xe \in \Lambda e\Lambda$, so there exist $z_i \in \Lambda$ with $xe = \sum_{i=1}^n x_i e y_i z_i$.
Multiplying by $e$ on the right yields
\[
xe = xe \cdot e = \sum_{i=1}^n x_i e y_i z_i e = \sum_{i=1}^n (x_i e)(e y_i z_i e).
\]
Since each $e y_i z_i e$ lies in $e\Lambda e$, the elements $x_1 e, \dots, x_n e$ generate $\Lambda e$ as an $e\Lambda e$-module.

(2) Now suppose in addition that $\Lambda e\Lambda$ is a projective $\Lambda$-module.  Since the elements $x_i e y_i$ generate it, there are maps
$f_1,\ldots,f_n\in\Hom_{\Lambda}(\Lambda e\Lambda,\Lambda)$ such that
\[
a = \sum_{i=1}^n x_i e y_i f_i(a) \quad \text{for all } a \in \Lambda e\Lambda.
\]
Define maps $g_i \colon \Lambda e \to e\Lambda e$ by
\[
g_i(xe) = e y_i f_i(xe) e \quad (i = 1, \dots, n).
\]
Because each $f_i$ is a homomorphism of $\Lambda$-modules, for any $w \in e\Lambda e$ we have
\[
g_i(xe \cdot w) = e y_i f_i(xe \cdot w) e = e y_i f_i(xe) w e = e y_i f_i(xe) e \cdot w = g_i(xe) \cdot w,
\]
where the last equality uses $w = ewe$. Thus $g_i \in \Hom_{e\Lambda e}(\Lambda e, e\Lambda e)$.

Finally, for any $x \in \Lambda$ we obtain
\[
xe = (xe)e = \sum_{i=1}^n x_i e y_i f_i(xe) e = \sum_{i=1}^n (x_i e)(e y_i f_i(xe) e) = \sum_{i=1}^n (x_i e) g_i(xe).
\]
Therefore $\{x_i e, g_i\}_{i=1}^n$ is a dual basis for $\Lambda e$ as a $e\Lambda e$-module, and consequently $\Lambda e$ is projective over $e\Lambda e$.
\end{proof}

For $\mathfrak p\in\Spec Z$,  $A_{\mathfrak p}=eB_{\mathfrak p}e$ and $(Be)_{\mathfrak p}=B_{\mathfrak p}e$. 
By \Cref{thm:tame-order-structure}, $B_{\mathfrak p}$ is hereditary whenever $\htp\mathfrak p\leq1$.
Together with \Cref{lem:corner-torsionless}, the evaluation map \eqref{eq:gamma-map} is an isomorphism at the height no more than one.

\begin{proposition}
\label[proposition]{prop:gamma-codim-one}
Under hypotheses \ref{H-R}--\ref{H-action}, for every
$\mathfrak p\in\Spec Z$ with $\htp\mathfrak p\leq1$, the localized
evaluation map
\[
  \gamma_{\mathfrak p}:
  B_{\mathfrak p}e\otimes_{A_{\mathfrak p}}
  \Hom_{A_{\mathfrak p}}(B_{\mathfrak p}e,A_{\mathfrak p})
  \longrightarrow\End_{A_{\mathfrak p}}(B_{\mathfrak p}e)
\]
is an isomorphism.
\end{proposition}

\begin{proof}
It follows from \Cref{thm:tame-order-structure} that $B_{\mathfrak p}$ is noetherian and hereditary.  
Hence the ideal $B_{\mathfrak p}eB_{\mathfrak p}$ is finitely generated and projective over $B_{\mathfrak p}$. 
Therefore \Cref{lem:corner-torsionless} shows that $B_{\mathfrak p}e$ is finitely generated projective over $eB_{\mathfrak p}e=A_{\mathfrak p}$.
It follows that $\gamma_{\mathfrak p}$ is an isomorphism.
\end{proof}

The preceding proposition gives the dimension bounds needed below.

\begin{corollary}
\label[corollary]{cor:gamma-support-dimension}
Under hypotheses \ref{H-R}--\ref{H-action}, let $N=\coker\gamma$.  Then
\begin{equation}
    \GKdim_ZN\leq d-2.
  \label{eq:N-dimension-bound}
\end{equation}
\end{corollary}

\begin{proof}
It follows from \Cref{lem:center-embedding} that all the modules in \eqref{eq:gamma-map} are finite over $Z$.
Therefore, for every $\mathfrak p\in\Spec Z$ with $\htp\mathfrak p\leq1$, the localization $N_{\mathfrak p}$ is the cokernel of $\gamma_{\mathfrak p}$ and is zero by \Cref{prop:gamma-codim-one}.  
This proves
\begin{equation}
     \Supp_ZN\subseteq
  \{\mathfrak p\in\Spec Z\mid\htp\mathfrak p\geq2\}.
  \label{eq:N-support}
\end{equation}

If $N=0$, then \eqref{eq:N-dimension-bound} is immediate. 
Suppose that $N\ne0$, and put $\overline Z=Z/\Ann_ZN$.  
Then by \cite[Lemma~5.3]{Krause-Lenagan}, 
\[
  \GKdim_ZN = \GKdim\overline Z.
\]
Since $\overline Z$ is a commutative affine $\kk$-algebra,
\cite[Theorem~8.2.14(i) and Corollary~6.4.8]{McConnell-Robson} yields
\[
  \GKdim\overline Z
  =\Kdim\overline Z
  =\dim\Supp_ZN.
\]
By \Cref{thm:tame-order-structure}, $Z$ is an affine domain of dimension $d$.
For every $\mathfrak p\in\Supp_ZN$, equation \eqref{eq:N-support} shows $\htp\mathfrak p\geq2$, and hence $\dim Z/\mathfrak p\leq d-2$.
Thus $\dim\Supp_ZN\leq d-2$, proving \eqref{eq:N-dimension-bound}.
\end{proof}

Condition (c) is proved as follows.

\begin{proposition}
\label[proposition]{prop:gamma-grade-two}
Under hypotheses \ref{H-R}--\ref{H-action}, the evaluation map $\gamma$ satisfies
\[
  j_B(\coker\gamma)\geq2.
\]
\end{proposition}

\begin{proof}
Let $N=\coker\gamma$. 
Since $N$ is a finitely generated module over both $B$, $Z$ and $R$, by \cite[Corollary~5.4]{Krause-Lenagan}, we have
\[
  \GKdim_RN = \GKdim_ZN = \GKdim_BN.
\]
Combining this equality with \eqref{eq:Frobenius-grade},
\eqref{eq:R-CM-PI}, and \eqref{eq:N-dimension-bound}, we obtain, when
$N\ne0$,
\begin{align*}
  j_B(N)
  &=j_R(N)\\
  &=d-\GKdim_RN\\
  &=d-\GKdim_ZN\\
  &\geq2.
\end{align*}
If $N=0$, the conclusion follows from the convention $j_B(0)=\infty$.
\end{proof}

We now prove \Cref{thm:intro-B}\ref{item:intro-B-Auslander}, the Auslander isomorphism under the additional hypothesis of trivial homological determinant.

\begin{theorem}
\label[theorem]{thm:PI-Hopf-Auslander}
Under hypotheses \ref{H-R}--\ref{H-hdet}, the Auslander map
\[
  \Phi:B=R\hsmash H\longrightarrow
  \gEnd_A(Be)\cong\gEnd_{R^H}(R)
\]
is an isomorphism of graded algebras.
\end{theorem}

\begin{proof}[Proof]
The three conditions in \Cref{thm:Morita-criterion} have been verified by \Cref{cor:Phi-injective}, \Cref{lem:nu-isomorphism} and \Cref{prop:gamma-grade-two} respectively.
It follows that
\[
  \Phi:B\xrightarrow{\ \sim\ }\gEnd_A(Be).
\]
Since $A\cong R^H$ and $Be\cong R$ as algebras and as $B$--$A$-bimodules, one obtains
\[
  R\hsmash H\cong\gEnd_{R^H}(R).
  \qedhere
\]
\end{proof}

The Auslander isomorphism immediately yields the expected pertinency bound.

\begin{corollary}
\label[corollary]{cor:PI-pertinency}
Under hypotheses \ref{H-R}--\ref{H-hdet}, if $d=\GKdim R\geq2$, then $p(R,H)\geq2$.
\end{corollary}

\begin{proof}
Combine \Cref{thm:PI-Hopf-Auslander} with \Cref{thm:BHZ-criterion}.
\end{proof}

\textbf{AI statement.}
The authors developed the results of this paper through repeated discussions with ChatGPT-5.6 Sol, guiding the AI throughout the process.
The authors verified the proofs and wrote the manuscript.
AI assisted with grammar checking and literature searches.


\begin{thebibliography}{99}

\bibitem{Ardakov-Brown}
K.~Ardakov and K.~A. Brown,
\newblock Primeness, semiprimeness and localisation in Iwasawa algebras,
\newblock \emph{Trans. Amer. Math. Soc.} \textbf{359} (2007),
1499--1515.

\bibitem{AS}
M.~Artin and W.~F. Schelter,
\newblock Graded algebras of global dimension $3$,
\newblock \emph{Adv. Math.} \textbf{66} (1987), 171--216.

\bibitem{Atiyah-Macdonald}
M.~F. Atiyah and I.~G. Macdonald,
\newblock \emph{Introduction to Commutative Algebra},
\newblock Addison--Wesley, Reading, MA, 1969.

\bibitem{Auslander-purity}
M.~Auslander,
\newblock On the purity of the branch locus,
\newblock \emph{Amer. J. Math.} \textbf{84} (1962), 116--125.

\bibitem{Auslander-rational}
M.~Auslander,
\newblock Rational singularities and almost split sequences,
\newblock \emph{Trans. Amer. Math. Soc.} \textbf{293} (1986), 511--531.

\bibitem{BGS-Koszul}
A.~Beilinson, V.~Ginzburg, and W.~Soergel,
\newblock Koszul duality patterns in representation theory,
\newblock \emph{J. Amer. Math. Soc.} \textbf{9} (1996), no.~2, 473--527.

\bibitem{BHZ-Auslander}
Y.-H.~Bao, J.-W.~He, and J.~J. Zhang,
\newblock Noncommutative Auslander theorem,
\newblock \emph{Trans. Amer. Math. Soc.} \textbf{370} (2018), 8613--8638.

\bibitem{BHZ-pertinency}
Y.-H.~Bao, J.-W.~He, and J.~J. Zhang,
\newblock Pertinency of Hopf actions and quotient categories of
Cohen--Macaulay algebras,
\newblock \emph{J. Noncommut. Geom.} \textbf{13} (2019), 667--710.

\bibitem{BCF}
J.~Bergen, M.~Cohen, and D.~Fischman,
\newblock Irreducible actions and faithful actions of Hopf algebras,
\newblock \emph{Israel J. Math.} \textbf{72} (1990), 5--18.

\bibitem{Brown-Hajarnavis}
K.~A. Brown and C.~R. Hajarnavis,
\newblock Homologically homogeneous rings,
\newblock \emph{Trans. Amer. Math. Soc.} \textbf{281} (1984), 197--208.

\bibitem{Buchweitz}
R.-O.~Buchweitz,
\newblock Morita contexts, idempotents, and Hochschild cohomology---with
applications to invariant rings,
\newblock in \emph{Commutative Algebra}, Contemp. Math. \textbf{331},
Amer. Math. Soc., 2003, 25--53.

\bibitem{Chevalley}
C.~Chevalley,
\newblock Invariants of finite groups generated by reflections,
\newblock \emph{Amer. J. Math.} \textbf{77} (1955), 778--782.

\bibitem{CKWZ-I}
K.~Chan, E.~Kirkman, C.~Walton, and J.~J. Zhang,
\newblock McKay correspondence for semisimple Hopf actions on regular graded
algebras, I,
\newblock \emph{J. Algebra} \textbf{508} (2018), 512--538.

\bibitem{CKWZ-II}
K.~Chan, E.~Kirkman, C.~Walton, and J.~J. Zhang,
\newblock McKay correspondence for semisimple Hopf actions on regular graded
algebras, II,
\newblock \emph{J. Noncommut. Geom.} \textbf{13} (2019), 87--114.

\bibitem{GKMW}
J.~Gaddis, E.~Kirkman, W.~F. Moore, and R.~Won,
\newblock Auslander's theorem for permutation actions on noncommutative
algebras,
\newblock \emph{Proc. Amer. Math. Soc.} \textbf{147} (2019), 1881--1896.

\bibitem{HVZ}
J.-W.~He, F.~Van Oystaeyen, and Y.~Zhang,
\newblock Hopf dense Galois extensions with applications,
\newblock \emph{J. Algebra} \textbf{476} (2017), 134--160.

\bibitem{Iyama-Takahashi}
O.~Iyama and R.~Takahashi,
\newblock Tilting and cluster tilting for quotient singularities,
\newblock \emph{Math. Ann.} \textbf{356} (2013), 1065--1105.

\bibitem{Jing-Zhang}
N.~Jing and J.~J. Zhang,
\newblock On the trace of graded automorphisms,
\newblock \emph{J. Algebra} \textbf{189} (1997), no.~2, 353--376.

\bibitem{Jorgensen-Zhang}
P.~J{\o}rgensen and J.~J. Zhang,
\newblock Gourmet's guide to Gorensteinness,
\newblock \emph{Adv. Math.} \textbf{151} (2000), 313--345.

\bibitem{Kirkman-Kuzmanovich}
E.~Kirkman and J.~Kuzmanovich,
\newblock Fixed subrings of Noetherian graded regular rings,
\newblock \emph{J. Algebra} \textbf{288} (2005), 463--484.

\bibitem{KKZ-rigidity}
E.~Kirkman, J.~Kuzmanovich, and J.~J. Zhang,
\newblock Rigidity of graded regular algebras,
\newblock \emph{Trans. Amer. Math. Soc.} \textbf{360} (2008), 6331--6369.

\bibitem{KKZ-Gorenstein}
E.~Kirkman, J.~Kuzmanovich, and J.~J. Zhang,
\newblock Gorenstein subrings of invariants under Hopf algebra actions,
\newblock \emph{J. Algebra} \textbf{322} (2009), 3640--3669.

\bibitem{Krause-Lenagan}
G.~R. Krause and T.~H. Lenagan,
\newblock \emph{Growth of Algebras and Gelfand--Kirillov Dimension},
\newblock revised ed., Graduate Studies in Mathematics \textbf{22},
Amer. Math. Soc., 2000.

\bibitem{Liu}
G.~Liu,
\newblock A note on the global dimension of smash products,
\newblock \emph{Comm. Algebra} \textbf{33} (2005), 2625--2627.

\bibitem{LPWZ-Koszul}
D.-M.~Lu, J.~H. Palmieri, Q.-S.~Wu, and J.~J. Zhang,
\newblock Koszul equivalences in $A_\infty$-algebras,
\newblock \emph{New York J. Math.} \textbf{14} (2008), 325--378.

\bibitem{McConnell-Robson}
J.~C. McConnell and J.~C. Robson,
\newblock \emph{Noncommutative Noetherian Rings}, revised ed.,
\newblock Graduate Studies in Mathematics \textbf{30}, Amer. Math. Soc., 2001.

\bibitem{Montgomery}
S.~Montgomery,
\newblock \emph{Hopf Algebras and Their Actions on Rings},
\newblock CBMS Regional Conference Series in Mathematics \textbf{82},
Amer. Math. Soc., 1993.

\bibitem{Mori}
I.~Mori,
\newblock McKay-type correspondence for AS-regular algebras,
\newblock \emph{J. Lond. Math. Soc.} \textbf{88} (2013), 97--117.

\bibitem{Mori-Ueyama}
I.~Mori and K.~Ueyama,
\newblock Ample group action on AS-regular algebras and noncommutative graded
isolated singularities,
\newblock \emph{Trans. Amer. Math. Soc.} \textbf{368} (2016), 7359--7383.

\bibitem{Passman-Quinn}
D.~S. Passman and D.~Quinn,
\newblock Burnside's theorem for Hopf algebras,
\newblock \emph{Proc. Amer. Math. Soc.} \textbf{123} (1995), no.~2, 327--333.

\bibitem{Rogalski-AS-regular}
D.~Rogalski,
\newblock Artin--Schelter regular algebras,
\newblock in \emph{Noncommutative Algebraic Geometry}, Math. Sci. Res. Inst.
Publ. \textbf{64}, Cambridge Univ. Press, Cambridge, 2016, 49--73.

\bibitem{RRZ}
M.~Reyes, D.~Rogalski, and J.~J. Zhang,
\newblock Skew Calabi--Yau algebras and homological identities,
\newblock \emph{Adv. Math.} \textbf{264} (2014), 308--354.

\bibitem{Shephard-Todd}
G.~C. Shephard and J.~A. Todd,
\newblock Finite unitary reflection groups,
\newblock \emph{Canad. J. Math.} \textbf{6} (1954), 274--304.

\bibitem{Skryabin-invariants}
S.~M. Skryabin,
\newblock Subrings of invariants for actions of finite-dimensional Hopf algebras,
\newblock in \emph{Proceedings of the Seminar of the Kazan' (Volga Region)
Federal University Department of Algebra and Mathematical Logic} (Russian),
Itogi Nauki Tekh. Ser. Sovrem. Mat. Prilozh. Temat. Obz. \textbf{158},
VINITI, Moscow, 2018, 40--80.

\bibitem{Smith-elliptic}
S.~P. Smith,
\newblock Some finite-dimensional algebras related to elliptic curves,
\newblock in \emph{Representation Theory of Algebras and Related Topics}
(Mexico City, 1994), CMS Conf. Proc. \textbf{19}, Amer. Math. Soc.,
Providence, RI, 1996, 315--348.

\bibitem{Stafford-VdB}
J.~T. Stafford and M.~Van den Bergh,
\newblock Noncommutative resolutions and rational singularities,
\newblock \emph{Michigan Math. J.} \textbf{57} (2008), 659--674.

\bibitem{Stafford-Zhang}
J.~T. Stafford and J.~J. Zhang,
\newblock Homological properties of (graded) Noetherian PI rings,
\newblock \emph{J. Algebra} \textbf{168} (1994), 988--1026.

\bibitem{Stephenson-Zhang}
D.~R. Stephenson and J.~J. Zhang,
\newblock Growth of graded Noetherian rings,
\newblock \emph{Proc. Amer. Math. Soc.} \textbf{125} (1997), 1593--1605.

\bibitem{Watanabe-I}
K.~Watanabe,
\newblock Certain invariant subrings are Gorenstein. I,
\newblock \emph{Osaka Math. J.} \textbf{11} (1974), 1--8.

\bibitem{Watanabe-II}
K.~Watanabe,
\newblock Certain invariant subrings are Gorenstein. II,
\newblock \emph{Osaka Math. J.} \textbf{11} (1974), 379--388.

\bibitem{Zhu}
R.~Zhu,
\newblock Auslander theorem for PI Artin--Schelter regular algebras,
\newblock \emph{Proc. Amer. Math. Soc.} \textbf{151} (2023), 3631--3643.

\end{thebibliography}
\end{document}